\documentclass[a4paper, 11pt]{article}
\usepackage{amsmath, amsthm, amssymb, array, mathrsfs, enumerate, enumitem}

\usepackage{authblk}
\usepackage{indentfirst}
\usepackage{cite}
\usepackage{hyperref}
\usepackage{cleveref}
\hypersetup{pdfborder={0 0 0}}

\DeclareMathOperator*{\esssup}{ess\,sup}

\newtheorem{theorem}{Theorem}[section]
\newtheorem{lemma}{Lemma}[section]
\newtheorem{proposition}{Proposition}[section]
\newtheorem{corollary}{Corollary}[section]

\newtheorem{example}{Example}[section]

\newtheorem{assumption}{Assumption}[section]
\newtheorem{remark}{Remark}[section]

\crefname{theorem}{Theorem}{Theorems}
\crefname{lemma}{Lemma}{Lemmas}
\crefname{proposition}{Proposition}{Propositions}
\crefname{corollary}{Corollary}{Corollaries}
\crefname{definition}{Definition}{Definitions}
\crefname{example}{Example}{Examples}
\crefname{remark}{Remark}{Remarks}
\crefname{assumption}{Assumption}{Assumptions}
\crefname{section}{Section}{Sections}
\crefname{subsection}{Section}{Sections}
\crefformat{equation}{#2(#1)#3}
\crefmultiformat{equation}{#2(#1)#3}{ and~#2(#1)#3}{, #2(#1)#3}{ and~#2(#1)#3}
\crefrangeformat{equation}{#3(#1)#4--#5(#2)#6}
\crefformat{enumi}{#2(#1)#3}

\def\1{\mathbf{1}}
\def\B{\mathscr{B}}

\def\dif{\mathrm{d}}
\def\e{\mathrm{e}}
\def\E{\mathbb{E}}
\def\Ex{\mathbf{E}}

\def\F{\mathcal{F}}

\def\N{\mathbb{N}}

\def\P{\mathbb{P}}
\def\Pr{\mathbf{P}}

\def\R{\mathbb{R}}

\def\Z{\mathbb{Z}}
\def\Var{\operatorname{Var}}

\begin{document}

\title{Sharp lower deviations and the first split time for branching processes in a random environment}
\author[a]{Panyi Chen\thanks{panyichen@mail.bnu.edu.cn}}
\author[a]{Mei Zhang\thanks{Corresponding author: meizhang@bnu.edu.cn}}
\affil[a]{Laboratory of Mathematics and Complex Systems (Ministry of Education), School of Mathematical Sciences, Beijing Normal University, Beijing 100875, P. R. China}
\maketitle

\begin{abstract}

We derive sharp asymptotic equivalents for the
annealed lower deviation probability $\P(Z_n\le\e^{t_n})$ of a
supercritical branching process $Z_n$ in an i.i.d.\ random environment. We identify a critical window of width \(\sqrt n\) in which the same Gaussian tail corrects the probability and normalizes the conditional limit law of the first split time \(\tau\). Suppose $Z_0=1$. Given the first environment, let $p_j$
be the probability of $j$ children and $m_0$ the mean number of children.
Assume that $p_0=0$ almost surely, $\P(0<p_1<1)>0$, $\log m_0$ is
non-lattice and $\E[Z_1^{1+\eta}/m_0]<\infty$ for some $\eta>0$.
Define $r>0$ by $\E[m_0^{-r}]=\E[p_1]$, and let $\theta_r$ and
$\sigma_r^2$ be the mean and variance of $\log m_0$ under the
environmental law tilted by $m_0^{-r}$.
For $t_n\to\infty$, put $u_n=(t_n-n\theta_r)/\sqrt n$.
If $u_n\to-\infty$, then
$\P(Z_n\le\e^{t_n})\sim C_*\E[p_1]^n\e^{rt_n}$
for an explicit constant $C_*\in(0,\infty)$.
If $u_n\to u\in\R$, the asymptotic acquires the additional factor
$\Phi(-u/\sigma_r)$, where $\Phi$ is the standard normal distribution
function. For $u_n\to+\infty$ and $(n\mu-t_n)/\sqrt n\to+\infty$, with
$\mu=\E\log m_0$, we obtain a single moving-tilt equivalent that allows
$t_n/n$ to approach either endpoint of $(\theta_r,\mu)$.
Conditional on the lower deviation, the first split time $\tau$ exhibits
a phase transition: Gaussian fluctuations below the critical window,
a truncated Gaussian limit within it, and an asymptotically geometric
delay above it in total variation, with a parameter that may depend on $n$.
The key to our proof is a first-split decomposition that enables us to obtain uniform inverse-moment estimates beyond the critical tilt, despite the divergence of the corresponding single-ancestor harmonic moment.
\end{abstract}

\noindent\textit{Mathematics Subject Classification (2020)}: 60J80; 60F10.
\bigskip

\noindent\textit{Key words and phrases}: branching process; random environment; lower deviations; first split time; harmonic moments; local limit theorem.

\section{Introduction}\label{sec:introduction}

In a branching process, the population can be unusually small at generation \(n\) because the first split occurs late. In a random environment, slow growth may also result from a succession of environments with low offspring means. The lower deviation probability thus reflects the interplay between the first split time and fluctuations of the associated environmental random walk.

We consider a supercritical branching process \((Z_n)_{n\ge 0}\) in an i.i.d. random environment (BPRE) starting from one individual. Given the first environment, let $p_j$ be the
probability of $j$ children and let $m_0$ be the offspring mean. We assume
that $p_0=0$ almost surely and $\P(0<p_1<1)>0$. Write
\[
 D_n=\{Z_n\le\e^{t_n}\},\qquad
 \tau=\inf\{k\ge1:Z_k\ge2\}.
\]
Since $\{\tau>k\}=\{Z_k=1\}$ and the future environment is independent
of the first $k$ generations, the annealed law satisfies
\[
 \P(\tau>k\mid D_n)
 =\E[p_1]^k\,\frac{\P(Z_{n-k}\le\e^{t_n})}{\P(D_n)},
 \qquad 0\le k\le n,\quad t_n\ge0.
\]
This identity provides a direct link between lower deviation probabilities and the conditional distribution of the first split time.

Smith and Wilkinson \cite{smith1969} introduced branching processes in
random environments. For fixed slopes, Bansaye and Berestycki \cite{BB}
obtained the lower deviation rate and a deterministic limit for the
conditional path $n^{-1}\log Z_{\lfloor ns\rfloor}$, $0\le s\le1$,
under their assumptions. Bansaye and B\"oinghoff \cite{2013ban,2014ban}
studied lower deviations and small positive population sizes when
extinction is possible.

To describe the change in the rate function, we use the parametrization
of Grama, Liu and Miqueu \cite{2017grama,grama2023}. Let $r>0$ satisfy
\[
 \E[m_0^{-r}]=\E[p_1].
\]
For $q\ge0$, let $\theta_q$ and $\sigma_q^2$ denote the mean and variance
of $\log m_0$ under the environmental law with density
$m_0^{-q}/\E[m_0^{-q}]$ relative to the original law. In particular,
$\theta_0=\mu=\E\log m_0$.

For a fixed slope $0<\theta<\mu$, Grama, Liu and Miqueu
\cite[Theorem~2.3, (2.26)--(2.28)]{2017grama} determine the exponential
decay rate. For one initial individual, their result reads
\begin{equation}\label{eq:fixed-slope-rate}
 -\lim_{n\to\infty}\frac{1}{n}\log\P(Z_n\le\e^{n\theta})
  =\begin{cases}
    -r\theta-\log\E[p_1], &0<\theta<\theta_r, \\
    -q\theta-\log\E[m_0^{-q}], &\theta_r\le\theta<\mu.
   \end{cases}
\end{equation}
Here $q\in(0,r]$ is determined by $\theta_q=\theta$ in the second case.
For $t_n\to\infty$ with $t_n=o(n)$, the same authors
\cite[Corollary~2.5, (2.36)]{2017grama} obtain
$n^{-1}\log\P(D_n)\to\log\E[p_1]$.
Both results assume $\E[m_0^\varepsilon]<\infty$ for some
$\varepsilon>0$, which follows from \cref{ass:joint-moment} by
conditional Jensen's inequality. Under our assumptions, both
logarithmic limits also follow from \cref{thm:critical-window,thm:moving-tilt}.

After giving upper bounds for fixed slopes in
\cite[Corollary~2.6, (2.37)]{2017grama}, Grama, Liu and Miqueu
explicitly raise the question of the exact asymptotics of
$\P(Z_n\le\e^{n\theta})$. The rate function alone does not determine
how the prefactor changes as $t_n/n$ approaches $\theta_r$.
Likewise, the macroscopic path limit of Bansaye and Berestycki
does not resolve the fluctuations of $\tau$.

Precise estimates are available in several related settings.
For geometric offspring laws allowing extinction, Denisov
\cite{Den22,Den24} obtained local estimates for $\P(Z_n=k)$, including
a Gaussian correction near the boundary between two deviation regimes.
Under conditions including $\P(m_0<1)>0$, Shklyaev \cite{Shklyaev2024}
derived sharp lower deviation estimates on compact slope intervals in
the first deviation region. Near the typical growth rate $\mu$, Grama,
Liu and Miqueu \cite{GLMcramer} established a Cram\'er expansion for
the lower tail. See also Buraczewski and Damek \cite{2022dar} for
related limit theorems and Buraczewski and Dyszewski \cite{2022bur}
for precise upper deviations.

Under the assumptions of \cref{subsec:model-assumptions}, we obtain
sharp equivalents for the cumulative lower tail $\P(D_n)$ without
restricting the offspring law to a particular parametric family.
We also determine the conditional fluctuations of $\tau$ in the same
three regimes. The transition occurs on the $\sqrt n$ scale around
$n\theta_r$.

\paragraph{Below and within the critical window.}
Suppose $t_n\to\infty$ and put $u_n=(t_n-n\theta_r)/\sqrt n$.
The critical window corresponds to bounded $u_n$.
If $u_n\to-\infty$, \cref{thm:critical-window} gives
\[
 \P(D_n)\sim C_*\E[p_1]^n\e^{rt_n},
\]
where $C_*>0$ is defined in \cref{eq:critical-constants}. This includes
arbitrarily slowly diverging thresholds $t_n$. Given $D_n$, the first
split time $\tau$ has Gaussian fluctuations of order $\sqrt{t_n}$ around
$n-t_n/\theta_r$ by \cref{cor:first-split-time}.

Within the critical window, suppose $u_n\to u\in\R$. Write
$F(u)=\Phi(-u/\sigma_r)$, where $\Phi$ is the standard normal distribution
function. By \cref{thm:critical-window,cor:first-split-time}, for $y\ge0$,
\[
 \frac{\P(D_n)}{\E[p_1]^n\e^{rt_n}}\longrightarrow C_*F(u),
 \qquad
 \P(\tau>y\sqrt n\mid D_n)\longrightarrow
 \frac{F(u+\theta_r y)}{F(u)}.
\]
To see the link, take $k=\lfloor y\sqrt n\rfloor$ in the identity for
$\P(\tau>k\mid D_n)$ at the start of the introduction. The window
parameter for the remaining $n-k$ generations satisfies
$(t_n-(n-k)\theta_r)/\sqrt{n-k}\to u+\theta_r y$.
The common factor $\E[p_1]^n\e^{rt_n}$ cancels.
The same Gaussian tail therefore gives the correction to the lower
deviation probability and the normalizing constant of the truncated
Gaussian limit of $\tau/\sqrt n$. At $u=0$ the prefactor is $C_*/2$
and the conditional limit is half-normal with scale $\sigma_r/\theta_r$.

\paragraph{Above the critical window.}
Suppose that
\[
 \frac{t_n-n\theta_r}{\sqrt n}\to+\infty,\qquad
 \frac{n\mu-t_n}{\sqrt n}\to+\infty.
\]
Thus $t_n/n$ can approach either endpoint of $(\theta_r,\mu)$, provided
its distance from each endpoint is large compared with $n^{-1/2}$.
Let $q_n\in(0,r)$ solve $\theta_{q_n}=t_n/n$
for all sufficiently large $n$. By \cref{thm:moving-tilt},
\[
 \P(D_n)\sim
 \frac{h_{q_n}(1)}{q_n\sigma_{q_n}\sqrt{2\pi n}}\,
       \E[m_0^{-q_n}]^n\e^{q_nt_n},
\]
where $h_q(1)$ is the tilted harmonic moment defined in
\cref{subsec:main-results}. The formula also covers each fixed slope
$t_n/n=\theta\in(\theta_r,\mu)$.

For the associated environmental random walk $S_n$ in
\cref{eq:random-walk}, the change of measure
\cref{eq:finite-change-of-measure} and \cref{lem:tilted-local-limit}
at $z=0$ give the same equivalent for $\P(S_n\le t_n)$ with $h_{q_n}(1)$
replaced by one. Indeed, $q_n\sqrt n\to\infty$ by
\cref{eq:tilt-derivatives}. Comparing with \cref{thm:moving-tilt} gives
\[
 \rho_n:=\frac{\P(Z_n\le\e^{t_n})}{\P(S_n\le t_n)}
 \sim h_{q_n}(1).
\]
By \cref{lem:critical-moments} and \cref{eq:critical-constants},
$h_q(1)\to1$ as $q\downarrow0$ and $h_q(1)\sim rC_* /(r-q)$ as
$q\uparrow r$.
For $x_n\to+\infty$ with $x_n=o(\sqrt n)$, these two limits and
$\theta'_q=-\sigma_q^2$ give the following comparison.
\[
 \begingroup
 \renewcommand{\arraystretch}{1.45}
 \begin{array}{@{\quad}c@{\qquad}c@{\qquad}c@{\quad}}
 \hline
 \text{Threshold }t_n & \text{Environmental tilt} & \text{Probability ratio} \\
 \hline
 \noalign{\vskip 5pt}
 n\mu-x_n\sqrt n
 & q_n\sim\dfrac{x_n}{\sigma_0^2\sqrt n}
 & \rho_n\to1 \\[8pt]
 n\theta_r+x_n\sqrt n
 & r-q_n\sim\dfrac{x_n}{\sigma_r^2\sqrt n}
 & \rho_n\sim rC_*\sigma_r^2\left(\dfrac{\sqrt n}{x_n}\right) \\[6pt]
 \hline
 \end{array}
 \endgroup
\]
In the moderate deviation range near $\mu$, the two probabilities are
asymptotically equivalent. In the second row, the ratio diverges on
the scale $\sqrt n/x_n$. The same scale governs the delay before the
first split.

Under the conditions of \cref{thm:moving-tilt},
\cref{cor:first-split-time} shows that the total variation distance
between the conditional law of $\tau-1$ given $D_n$ and a geometric
law on $\{0,1,\ldots\}$ tends to zero. Its success probability is
$1-\E[p_1]/\E[m_0^{-q_n}]$. In the second row of the table, under $\P(\,\cdot\mid D_n)$, we obtain that
\[
 \frac{\theta_r x_n}{\sigma_r^2\sqrt n}(\tau-1)
 \xrightarrow{\mathrm d}\operatorname{Exp}(1).
\]

\paragraph{Proof idea.}
The divergence of $h_q(1)$ as $q\uparrow r$ prevents us from simply
setting $q=r$ in the moving-tilt formula. Conditioning on the first
split leaves at least two individuals. The strict inequality
$\E[p_1^2]<\E[p_1]$ then allows us to control inverse moments of order
greater than $r$ uniformly for tilts near $r$
(\cref{lem:critical-moments}). Together with a weighted martingale
approximation, these bounds yield the uniform local estimate after
the first split in \cref{prop:post-split-estimates}. Summing over
possible split times gives a Gaussian profile truncated by the
finite time horizon in the critical window and geometric weights
above it.

\subsection{Model and assumptions}\label{subsec:model-assumptions}

The random environment is represented by
a sequence $\xi=(\xi_0,\xi_1,\ldots)$ of independent and identically
distributed random variables taking values in a measurable space $\Xi$.
For each $e\in\Xi$, let $\{p_i(e): i\in\N\}$ be an offspring distribution
on $\N=\{0,1,2,\ldots\}$. The map $e\mapsto p_i(e)$ is measurable for
each $i\in\N$. The generating function in generation $n$ is
\[
 f_n(s)=\sum_{i=0}^\infty p_i(\xi_n)s^i, \qquad
 s\in[0,1].
\]
Define the process $(Z_n)_{n\ge 0}$ by the relations
\begin{equation}\label{eq:population-recursion}
 Z_0=1, \qquad Z_{n+1}=\sum_{i=1}^{Z_n}N_{n,i}, \qquad n\ge 0,
\end{equation}
where $N_{n,i}$ is the number of children of the $i$th individual in
generation $n$. Conditionally on the environment $\xi$, the random
variables $N_{n,i}$, $n\ge 0$, $i\ge 1$, are mutually independent, and
for each $n$ the variables $N_{n,i}$ have a common probability
generating function $f_n$.

We denote by $\Pr_\xi$ the \textit{quenched law}, i.e.\ the conditional
law given $\xi$, and by $\nu$ the law of $\xi$. The joint law of
the offspring array and the environment,
\[
 \P(\dif x, \dif\xi)=\Pr_\xi(\dif x)\nu(\dif\xi),
\]
is called the \textit{annealed law}.
The corresponding quenched and annealed expectations are denoted by
$\Ex_\xi$ and $\E$, respectively.

Write $p_i=p_i(\xi_0)$ and put
\[
 m(e)=\sum_{i=0}^\infty i p_i(e), \qquad m_n=m(\xi_n), \qquad
 \Pi_n=\prod_{i=0}^{n-1}m_i=\Ex_\xi Z_n, \qquad \Pi_0=1.
\]
We assume throughout that
\[
 p_0=0\quad\text{almost surely}, \qquad \P(0<p_1<1)>0.
\]
Thus $m_n\ge 1$ almost surely. We consider the associated random walk
\begin{equation}\label{eq:random-walk}
 S_n=\log\Pi_n=\sum_{i=0}^{n-1}X_i, \qquad X_i=\log m_i, \qquad S_0=0.
\end{equation}
The increments are nonnegative and i.i.d. We work throughout with
$0<\sigma^2:=\Var(\log m_0)<\infty$. As $m_0>1$ on $\{0<p_1<1\}$,
we have $\mu:=\E\log m_0\in(0,\infty)$, so the BPRE is supercritical.

For the main results we impose the following two assumptions,
which in particular ensure the variance condition above.

\begin{assumption}\label{ass:joint-moment}
For some $\eta>0$,
\[
 \E\left[\frac{Z_1^{1+\eta}}{m_0}\right]<\infty.
\]
\end{assumption}

\begin{assumption}\label{ass:nonlattice}
The law of $\log m_0$ is non-lattice, i.e.\ it is not supported on
$d+h\Z$ for any $d\in\R$ and $h>0$.
\end{assumption}

Indeed, conditional Jensen's inequality gives
$\E m_0^\eta\le\E[Z_1^{1+\eta}/m_0]<\infty$ under
\cref{ass:joint-moment}. Since $m_0\ge1$, this implies
$\E[(\log m_0)^2]<\infty$, and \cref{ass:nonlattice} excludes a
degenerate distribution.

Let $W_n=Z_n/\Pi_n$ be the normalized population size. Then $(W_n)_{n\ge 0}$
is a nonnegative martingale under both the quenched and the annealed
laws with respect to the filtration
\[
 \F_0=\sigma(\xi), \qquad
 \F_n=\sigma(\xi, N_{k,i}: 0\le k<n, \ i\ge 1), \quad n\ge 1.
\]
The limit $W=\lim_{n\to\infty}W_n$ therefore exists $\P$-almost surely.
Under \cref{ass:joint-moment}, the inequality
$\log^+x=\max\{0,\log x\}\le x^\eta/\eta$ for $x>0$ gives
\[
 \E\left[\frac{Z_1\log^+ Z_1}{m_0}\right]
 \le\frac1\eta\E\left[\frac{Z_1^{1+\eta}}{m_0}\right]<\infty.
\]
Thus, by Tanny's theorem \cite[Theorem~2, equations~(7)--(10)]{TANNY1988123},
$\Ex_\xi W=1$ and $W>0$ almost surely since $p_0=0$.
Since $W_n\ge 0$ and $\E W_n=\E W=1$, the almost sure convergence
also holds in $L^1$. Using
\begin{equation}\label{eq:log-population-decomposition}
 \log Z_n=S_n+\log W_n
\end{equation}
and the strong law of large numbers, we obtain
\[
 \frac{1}{n}\log Z_n\to\mu\quad\text{almost surely}.
\]
In particular, $Z_n\to\infty$ almost surely.

For $Z_0=j\in\N_+=\{1,2,\ldots\}$, we write $\P_j, \E_j$ and
$\Pr_{\xi,j}, \Ex_{\xi,j}$ for the annealed and quenched laws and
expectations. When $j=1$, we may omit the subscript $1$. The $j$ ancestral families
share the same environment and are independent conditionally on it.
We retain the normalization $W_n=Z_n/\Pi_n$, so that $W_0=j$.

Let $\nu_0$ be the law of $\xi_0$, so that $\nu=\nu_0^{\otimes\N}$.
Following Grama, Liu and Miqueu \cite[(2.15)]{2017grama},
for $q\ge 0$ we replace $\nu_0$ in each generation by
\phantomsection\label{def:tilted-laws}
\begin{equation}\label{eq:tilted-environment-law}
\nu_0^{(q)}(\dif e)=\frac{m(e)^{-q}}{\E[m_0^{-q}]}\nu_0(\dif e),
\end{equation}
and leave the conditional offspring laws unchanged. We denote the
resulting law and expectation by $\P_j^{(q)}$ and $\E_j^{(q)}$,
respectively, and omit $j$ for quantities depending only on the
environment. Under each tilt, $(W_n)$ remains a nonnegative martingale.
We set $W=\lim_{n\to\infty} W_n$ wherever the finite limit exists and $W=0$ elsewhere.

For the change of measure up to generation $n$, we use the filtration
\[
 \B_n=\sigma(\xi_k, N_{k,i}: 0\le k<n, \ i\ge 1), \quad n\ge 0.
\]
Here $\B_0$ is trivial and $\B_n$ records only the first $n$ environmental states and offspring arrays.
For every nonnegative $\B_n$-measurable $Y$, independence gives
\begin{equation}\label{eq:finite-change-of-measure}
 \left.\frac{\dif\P_j^{(q)}}{\dif\P_j}\right|_{\B_n}
 =\frac{\e^{-qS_n}}{\E[m_0^{-q}]^n}, \qquad
 \E_jY=\E[m_0^{-q}]^n\E_j^{(q)}[\e^{qS_n}Y].
\end{equation}

For one ancestor, the critical tilt is determined by
$\E[m_0^{-r}]=\E[p_1]$ (see \cite[p.~1938, equations~(2.13)--(2.14)]{grama2023}).
Since $p_0=0$ and the environments are i.i.d., at $q=r$ the
normalizing factor in \cref{eq:finite-change-of-measure} satisfies
\[
 \E[m_0^{-r}]^n=\E[p_1]^n=\P(Z_n=1).
\]

\begin{lemma}\label{lem:critical-root}
Under the standing assumptions, $0<\E[p_1^2]<\E[p_1]<1$ and the equation
\begin{equation}\label{eq:critical-root}
 \E[m_0^{-r}]=\E[p_1]
\end{equation}
has a unique solution $r\in(0,\infty)$.
\end{lemma}

\begin{proof}
The strict inequalities follow from $\P(0<p_1<1)>0$. Since $p_0=0$
almost surely, $\{m_0=1\}=\{p_1=1\}$ up to a null set. Thus $q\mapsto\E[m_0^{-q}]$ is
continuous and strictly decreasing on $[0,\infty)$, with value one at
zero and, by the dominated convergence theorem,
\[
 \lim_{q\to\infty}\E[m_0^{-q}]
 =\P(m_0=1)=\P(p_1=1)<\E[p_1].\qedhere
\]
\end{proof}

With the notation in \cref{eq:tilted-environment-law}, we have for $q\ge 0$,
\[
 \theta_q=\E^{(q)}X_0, \qquad
 \sigma_q^2=\E^{(q)}[(X_0-\theta_q)^2].
\]
We have $\theta_0=\mu$ and $\sigma_0=\sigma$. The equivalence of $\nu_0^{(q)}$ and
$\nu_0$ gives $\theta_q>0$ and $\sigma_q>0$.

Since $X_0\ge 0$ and $\E X_0^2<\infty$, we may differentiate under the
expectation. For $q\ge 0$, with right derivatives at zero, we obtain
\begin{equation}\label{eq:tilt-derivatives}
 \frac{\dif}{\dif q}\log\E[m_0^{-q}]=-\theta_q, \qquad
 \theta'_q=-\E^{(q)}[X_0^2]+\theta_q^2=-\sigma_q^2<0.
\end{equation}
Thus $\theta_q$ decreases strictly from $\mu$ to $\theta_r>0$ as $q$
increases from $0$ to $r$. This proves the uniqueness of $q$ in
\cref{eq:fixed-slope-rate}. At $\theta=\theta_r$ we have $q=r$, so the two
expressions agree by \cref{eq:critical-root}. Since $\theta_r>0$, the
BPRE remains supercritical under $\P_1^{(r)}$.
Under \cref{ass:joint-moment} we may differentiate to all orders since
\[
 X_0^a\le C_{a,\eta}m_0^\eta
 \qquad\text{for every integer }a\ge 0.
\]

The standard normal density and distribution function are denoted by
$\phi(x)=(2\pi)^{-1/2}\e^{-x^2/2}$ and $\Phi(x)$, respectively.
For an event $A$ with indicator $\1_A$, we write $\E[Y; A]=\E[Y\1_A]$.
For positive sequences $(a_n)$ and $(b_n)$, $a_n\sim b_n$ means that
$a_n/b_n\to 1$. A uniform equivalent means that this ratio tends to one uniformly
over the indicated range.

\subsection{Main results}\label{subsec:main-results}

To express the limiting ratio in \cref{thm:critical-window}, we
introduce the tilted harmonic moments
\[
 h_q(j)=\E_j^{(q)}W^{-q}\quad(q>0), \qquad h_0(j)=1, \qquad j\ge 1,
\]
with $0^{-q}=\infty$ for $q>0$. For $j\ge 2$, we weight $h_q(j)$ by
the probability $\P_1(Z_1=j)=\E[p_j]$ under the original law.
We set
\begin{equation}\label{eq:critical-constants}
 B(q)=\E_1[h_q(Z_1); \,Z_1\ge 2]
     =\sum_{j\ge 2}\E[p_j]h_q(j), \qquad
 C_*=\frac{B(r)}{r\theta_r\E[p_1]}.
\end{equation}
Under \cref{ass:joint-moment}, \cref{lem:critical-moments} gives
\[
 0<B(r)<\infty, \qquad h_q(1)<\infty\quad(0\le q<r).
\]

The ratio $B(r)/\E[p_1]$ is the constant $C(1,r)$ in the critical
harmonic moment asymptotic of Grama, Liu and Miqueu
\cite[(3.25)]{2017grama}.

\begin{samepage}
We now state our main results.

\begin{theorem}\label{thm:critical-window}
Suppose \cref{ass:joint-moment,ass:nonlattice} hold.
For $t_n\to\infty$ with $(n\theta_r-t_n)/\sqrt n\to+\infty$,
\begin{equation}\label{eq:subthreshold-asymptotic}
 \P_1(Z_n\le \e^{t_n})\sim C_*\E[p_1]^n\e^{rt_n},\qquad n\to\infty.
\end{equation}
In particular, this holds if $t_n\to\infty$ and $\limsup t_n/n<\theta_r$.
For $t_n=n\theta_r+u\sqrt n+o(\sqrt n)$ with $u\in\R$,
\begin{equation}\label{eq:critical-window-limit}
 \frac{\P_1(Z_n\le \e^{t_n})}{\E[p_1]^n\e^{rt_n}}
 \longrightarrow C_*\Phi(-u/\sigma_r),\qquad n\to\infty.
\end{equation}
\end{theorem}
\end{samepage}

\begin{theorem}\label{thm:moving-tilt}
Suppose \cref{ass:joint-moment,ass:nonlattice} hold.
Let $(t_n)$ satisfy
\[
 \frac{t_n-n\theta_r}{\sqrt n}\to+\infty,\qquad
 \frac{n\mu-t_n}{\sqrt n}\to+\infty.
\]
Then
\begin{equation}\label{eq:moving-tilt-asymptotic}
 \P_1(Z_n\le \e^{t_n})
 \sim \frac{\E_1^{(q_n)}W^{-q_n}}{q_n\sigma_{q_n}\sqrt{2\pi n}}
       \E[m_0^{-q_n}]^n\e^{q_nt_n},\qquad n\to\infty,
\end{equation}
where, for all sufficiently large $n$, $q_n\in(0,r)$ is uniquely
determined by $\theta_{q_n}=t_n/n$.
\end{theorem}

The same three regimes govern the conditional law of the first split time
given $Z_n\le\e^{t_n}$.

\begin{corollary}\label{cor:first-split-time}
Suppose \cref{ass:joint-moment,ass:nonlattice} hold. Let
$\tau=\inf\{k\ge 1: Z_k\ge 2\}$ be the generation of the first split and
put $D_n=\{Z_n\le\e^{t_n}\}$. The following limits hold under
$\P_1(\,\cdot\mid D_n)$ as $n\to\infty$.
\begin{enumerate}[label=\textup{(\roman*)},leftmargin=*,itemsep=4pt]
\item  
If $t_n\to\infty$ and $(n\theta_r-t_n)/\sqrt n\to+\infty$, then
\[
 \frac{\theta_r^{3/2}}{\sigma_r\sqrt{t_n}}
 \left(\tau-n+\frac{t_n}{\theta_r}\right)
 \xrightarrow{\mathrm d}\mathcal N(0,1).
\]
\item  
If $t_n=n\theta_r+u\sqrt n+o(\sqrt n)$ for some $u\in\R$, then, for $y\ge 0$,
\[
 \P_1\!\left(\frac{\tau}{\sqrt n}>y\,\middle|\,D_n\right)
 \longrightarrow \frac{\Phi(-(u+\theta_r y)/\sigma_r)}{\Phi(-u/\sigma_r)}.
\]
For $X\sim\mathcal N(-u/\theta_r,\sigma_r^2/\theta_r^2)$, this ratio is
$\P(X>y\mid X>0)$. At $u=0$ the limit law is half-normal with scale
$\sigma_r/\theta_r$.
\item  
Let $(t_n)$ satisfy the conditions of \cref{thm:moving-tilt} and let
$q_n$ be defined there. Set
\[
 d_n=\log\frac{\E[m_0^{-q_n}]}{\E[p_1]},\qquad
 \pi_n(k)=(1-\e^{-d_n})\e^{-kd_n},\quad k\in\N.
\]
The total variation distance between the conditional law of $\tau-1$
and the geometric law $\pi_n$ tends to zero, that is,
\[
 \frac12\sum_{k\ge0}\left|\P_1(\tau-1=k\mid D_n)-\pi_n(k)\right|
 \longrightarrow 0.
\]
If, in addition, $t_n/n\to\theta_r$, then
\[
 \theta_r(r-q_n)(\tau-1)\xrightarrow{\mathrm d}\operatorname{Exp}(1),
\]
where $\operatorname{Exp}(1)$ denotes the exponential distribution with mean one.
\end{enumerate}
\end{corollary}

\begin{example}[Geometric offspring]\label{ex:geometric-offspring}
Let $\log m_0$ be uniform on $[1,2]$ and let
$p_j=m_0^{-1}(1-m_0^{-1})^{j-1}$ for $j\ge1$.
Here $p_1=m_0^{-1}$, so $r=1$. Since $\log m_0$ has a density
and $\E[Z_1^2/m_0]=2\E m_0-1<\infty$, \cref{ass:joint-moment,ass:nonlattice} hold.

The generating functions $g_m(s)=s/[m-(m-1)s]$ satisfy
$g_m\circ g_{m'}=g_{mm'}$. Thus, given $\xi$, $Z_n$ is geometric with mean
$\Pi_n$. As $\Pi_n\to\infty$, the conditional law of $Z_n/\Pi_n$ converges
to $\mathrm{Exp}(1)$. Thus $W$ has this law under every tilt, and
$h_q(1)=\Gamma(1-q)$ for $0\le q<1$. By \cref{eq:critical-constants,eq:critical-pole},
\[
 C_*=\lim_{q\uparrow1}(1-q)h_q(1)=\lim_{q\uparrow1}\Gamma(2-q)=1.
\]
At the critical threshold, \cref{eq:critical-window-limit} therefore gives
\[
 \P_1(Z_n\le\e^{n\theta_1})
 \sim \tfrac12(\e^{-1}-\e^{-2})^n\e^{n\theta_1},
 \qquad \theta_1=\frac{2\e-3}{\e-1}.
\]
\end{example}

\section{Uniform tilted moments and martingale approximation}\label{sec:uniform-moments}

In this section we estimate the moments of $W_n$ under the change of
measure \cref{eq:finite-change-of-measure}. By \cref{eq:log-population-decomposition},
\[
\e^{q(S_n-t)}\le W_n^{-q}\qquad\text{on }\{Z_n\le\e^t\}, \quad q\ge 0.
\]
Similarly, for $k<n$,
\[
 \e^{q(S_n-t)}\le W_k^{-q}\qquad\text{on }\{S_n+\log W_k\le t\}, \quad q\ge 0.
\]
Following Grama, Liu and Miqueu
\cite[proof of Lemma~4.2, equations~(4.11), (4.13) and~(4.16)]{GLMcramer},
we replace $\log W_n$ by $\log W_k$ before conditioning on $\B_k$.
Under the assumptions of \cref{lem:weighted-freezing},
\cref{eq:weighted-freezing} bounds the contribution from
$|\log W_n-\log W_k|>\epsilon$ for either weight.
On the complementary event we use the thresholds $t-\epsilon$ and $t+\epsilon$.

The first split leaves at least two individuals. Under
\cref{ass:joint-moment}, we will bound $\E_j^{(q)}W_n^{-v}$ for some
$v>r$, uniformly in $j\ge 2$, $n\ge 0$ and $q$ near $r$.

Unless otherwise stated, $C$ and $C_j$ denote finite positive constants
that may change from one estimate to the next. The subscript $j$ indicates
possible dependence on the initial population.
For an interval of tilts $K=[a,b]$, we allow $a=b$.

\begin{remark}\label{rem:tilted-moments}
Under their boundedness conditions~(2.11), Grama, Liu and Miqueu
\cite[Theorem~2.1(b)]{grama2023} prove that for every $a>0$,
\[
 \E_j W^{-a}<\infty \quad\text{if and only if}\quad \E[p_1^j m_0^a]<1.
\]
Under their moment conditions~(2.10), part~(a) of the same theorem gives
$\E_j W^{-a}<\infty$ for some $a>0$. In \cite[Lemma~3.1]{2017grama},
the authors state the criterion for $0<a<b$ when $\E m_0^b<\infty$.

The inverse moment bound in \cite[Theorem~3.2]{GLMcramer} concerns
densities proportional to $m_0^\lambda$ for small $\lambda\ge 0$.
For the tilt by $m_0^{-q}$ in \cref{eq:tilted-environment-law},
we give a direct proof of the uniform bound in \cref{lem:inverse-moments}.
\end{remark}

\subsection{Uniform inverse moments}

For comparison, consider a supercritical Galton--Watson process with
mean $m>1$, $p_0=0$, $0<p_1<1$ and $\E_1[Z_1\log^+ Z_1]<\infty$.
Let $v>0$ and $j_0\in\N_+$ satisfy $p_1^{j_0}m^v<1$.
By Piau \cite[p.~471, Lemma~2 and Corollary~3]{Piau2006} and Lyapunov's
inequality, for all $j\ge j_0$ and $n\ge 0$,
\[
 j^v\E_j W_n^{-v}
 \le \bigl(\E_1 W_n^{-v/j}\bigr)^j
 \le \bigl(\E_1 W_n^{-v/j_0}\bigr)^{j_0}\le C.
\]
Under $\P_j$, $W_n=\sum_{i=1}^j W_n^{(i)}$, where the summands
are independent copies of $W_n$ under $\P_1$. The arithmetic--geometric
mean inequality and independence give
\[
 j^v\E_j W_n^{-v}
 =\E_j\!\left[\left(\frac{W_n}{j}\right)^{-v}\right]
 \le \E_j\!\left[\prod_{i=1}^j\bigl(W_n^{(i)}\bigr)^{-v/j}\right]
 =\bigl(\E_1 W_n^{-v/j}\bigr)^j.
\]
Lyapunov's inequality then applies to $W_n^{-v}$ with exponents
$1/j\le 1/j_0$.

In a BPRE, the $j$ ancestral families share the same environment
and are independent conditionally on $\xi$. Applying the preceding
argument conditionally and then averaging over $\xi$ gives the first
inequality below, while Jensen's inequality gives the second.
\[
 j^v\E_j W_n^{-v}
 \le \E\!\left[\bigl(\Ex_{\xi,1} W_n^{-v/j}\bigr)^j\right],
 \qquad
 \E\!\left[\bigl(\Ex_{\xi,1} W_n^{-v/j}\bigr)^j\right]
 \ge \bigl(\E_1 W_n^{-v/j}\bigr)^j.
\]
Recovering the Galton--Watson bound this way would require the reverse
of the second inequality.

To overcome this difficulty, we adapt the one-step comparison
argument of Gonz\'alez et al.\ \cite[v2, p.~26, proof of Lemma~3.22]{GMPV2026}.
The key to obtaining a uniform bound in \cref{lem:inverse-moments} is to
construct a single function $V$ that satisfies the comparison inequality
for all $q$ in a compact interval~$K$.

In the proofs of \cref{lem:inverse-moments,lem:martingale}, we use
the following equivalent form of \cref{ass:joint-moment}. For some
$1<p\le2$ and $\delta>0$,
\begin{equation}\label{eq:mixed-moment}
 \E\left[m_0^\delta\left(1+\left|\frac{Z_1}{m_0}-1\right|^p\right)\right]
 <\infty.
\end{equation}
To see this, put $R=Z_1/m_0$. Under \cref{ass:joint-moment}, take
$\delta=\min\{\eta,1\}$ and $p=1+\delta$. Since $|R-1|^p\le1+R^p$
and $Z_1\ge1$,
\[
 \E[m_0^\delta(1+|R-1|^p)]
 \le 2\E m_0^\delta+\E[Z_1^{1+\delta}/m_0]<\infty.
\]
Conversely, for $\eta=\min\{\delta,p-1\}$, the bound $m_0\ge1$ gives
$Z_1^{1+\eta}/m_0\le C_p m_0^\delta(1+|R-1|^p)$.
For example, if $\E m_0^\lambda<\infty$ and
$\esssup_\xi\Ex_\xi R^s<\infty$ for some $\lambda>0$ and $s>1$,
conditioning on $\xi$ gives \cref{ass:joint-moment} with
$\eta=\min\{\lambda,s-1\}$.

For the rest of this section, fix any $1<p\le2$ and $\delta>0$
satisfying \cref{eq:mixed-moment}.

\begin{lemma}\label{lem:inverse-moments}
Suppose \cref{ass:joint-moment} holds.
Let $K=[a,b]$ with $0\le a\le b<\infty$.
Fix $j_0\in\N_+$ and $0<v\le\delta+a$. If
\begin{equation}\label{eq:inverse-moment-condition}
 \sup_{q\in K}\E^{(q)}[p_1^{j_0}m_0^v]<1,
\end{equation}
then there is a constant $C=C(a,b,j_0,v)<\infty$ such that
\[
 \E_j^{(q)}W_n^{-v}\le Cj^{-v},
 \qquad q\in K, \ j\ge j_0, \ n\ge 0.
\]
The same bound holds at $n=\infty$, i.e. $\E_j^{(q)} W^{-v}\le Cj^{-v}$.
\end{lemma}

\begin{proof}
By the branching property, given $\B_1$, $m_0W_{n+1}$ has the law of
$W_n$ under $\P_{Z_1}^{(q)}$. Hence
\begin{equation}\label{eq:first-generation-inverse-moment}
 \E_j^{(q)}[W_{n+1}^{-v}\mid\B_1]=m_0^v\E_{Z_1}^{(q)}W_n^{-v}.
\end{equation}
Since $W_0=j$ and $Z_1\ge j$, it suffices to find a function $V$ such that
\[
 j^{-v}\le V(j)\le Cj^{-v}, \qquad
 \sup_{q\in K}\E_j^{(q)}[m_0^vV(Z_1)]\le V(j)
 \quad(j\ge j_0).
\]

For every $j\ge 1$, under $\Pr_{\xi,j}$ the sum $Z_1=\sum_{i=1}^j N_{0,i}$
has i.i.d.\ summands with mean $m_0$. By the von Bahr--Esseen inequality
\cite{vonBahrEsseen1965},
\begin{equation}\label{eq:conditional-offspring-moment}
 \begin{aligned}
 \Ex_{\xi,j}\left|\frac{Z_1}{jm_0}-1\right|^p
 &=j^{-p}\Ex_{\xi,j}\left|\sum_{i=1}^j
       \left(\frac{N_{0,i}}{m_0}-1\right)\right|^p\\
 &\le C_pj^{1-p}\Ex_{\xi,1}\left|\frac{Z_1}{m_0}-1\right|^p.
 \end{aligned}
\end{equation}
For $\beta>0$ and $y\ge m_0^{-1}$, we have
\[
 0\le y^{-\beta}-1+\beta(y-1)\le C_\beta(1+m_0^\beta)|y-1|^p.
\]
Indeed, the lower bound follows from convexity. For $|y-1|\le 1/2$,
Taylor's theorem gives an upper bound $C_\beta|y-1|^2\le C_\beta|y-1|^p$.
For $|y-1|>1/2$, we use
\[
 y^{-\beta}+1+\beta|y-1|\le m_0^\beta+1+\beta|y-1|
 \le C_\beta(1+m_0^\beta)|y-1|^p.
\]
Taking $y=Z_1/(jm_0)\ge m_0^{-1}$ and using $\Ex_{\xi,j}Z_1=jm_0$
and \cref{eq:conditional-offspring-moment}, we obtain
\begin{equation}\label{eq:one-generation-inverse-moment}
 \Ex_{\xi,j}\left[\left(\frac{Z_1}{jm_0}\right)^{-\beta}\right]
 \le 1+C_\beta(1+m_0^\beta)j^{1-p}\Ex_{\xi,1}
 \left|\frac{Z_1}{m_0}-1\right|^p.
\end{equation}

To absorb the error of order $j^{1-p}$ in \cref{eq:one-generation-inverse-moment},
we consider both $\beta=v$ and $\beta=v+\epsilon$, where $0<\epsilon<p-1$.
For $q\in[a,b]$, we have $v-q\le v-a\le\delta$. Since $m_0\ge1$
almost surely, $m_0^{v-q}\le m_0^\delta$ and $m_0^{-q}\ge m_0^{-b}$.
Thus, by \cref{eq:finite-change-of-measure} with $n=1$ and
the mixed moment bound \cref{eq:mixed-moment},
\[
 \begin{aligned}
 \sup_{q\in K}\E_1^{(q)}\left[m_0^v
 \left(1+\left|\frac{Z_1}{m_0}-1\right|^p\right)\right]
 &=\sup_{q\in K}\frac{\E\left[m_0^{v-q}
 \left(1+\left|\dfrac{Z_1}{m_0}-1\right|^p\right)\right]}
 {\E[m_0^{-q}]}\\
 &\le \frac{\E\left[m_0^\delta
 \left(1+\left|\dfrac{Z_1}{m_0}-1\right|^p\right)\right]}
 {\E[m_0^{-b}]}<\infty.
 \end{aligned}
\]
For $\beta\in\{v, v+\epsilon\}$, we have
\[
 m_0^{v-\beta}(1+m_0^\beta)\le 2m_0^v.
\]
Thus \cref{eq:one-generation-inverse-moment} yields, uniformly in $q\in K$,
\begin{equation}\label{eq:inverse-moment-drift}
 \begin{aligned}
 j^\beta\E_j^{(q)}[m_0^vZ_1^{-\beta}]
 &=\E^{(q)}\left[m_0^{v-\beta}\Ex_{\xi,j}
        \left[\left(\frac{Z_1}{jm_0}\right)^{-\beta}\right]\right]\\
 &\le \E^{(q)}m_0^{v-\beta}+Cj^{1-p}.
 \end{aligned}
\end{equation}
Since $m_0\ge 1$ and $\P(m_0>1)>0$, we have
$\E^{(q)}m_0^{-\epsilon}<1$ for each $q\in K$. By continuity in $q$
and compactness of $K$,
\[
 \sup_{q\in K}\E^{(q)}m_0^{-\epsilon}<1.
\]
Put
\[
 V(j)=j^{-v}+j^{-v-\epsilon}.
\]
Adding the two bounds in \cref{eq:inverse-moment-drift}, we obtain
\[
 \sup_{q\in K}\E_j^{(q)}[m_0^vV(Z_1)]
 \le j^{-v}+j^{-v-\epsilon}
 \left(\sup_{q\in K}\E^{(q)}m_0^{-\epsilon}+Cj^{1-p+\epsilon}\right)
 \le V(j)
\]
for all sufficiently large $j$, since $1-p+\epsilon<0$.

As $Z_1\ge j$, we can redefine $V$ at the remaining states in decreasing
order down to $j_0$. Given the values $V(i)$ for $i>j$, choose
$V(j)\ge j^{-v}$ large enough that
\[
 \sup_{q\in K}\E_j^{(q)}[m_0^vV(Z_1); Z_1>j]
 \le\left(1-\sup_{q\in K}\E^{(q)}[m_0^vp_1^j]\right)V(j).
\]
The left-hand side is bounded by
\[
 \Bigl(\sup_{i>j}V(i)\Bigr)\sup_{q\in K}\E^{(q)}m_0^v<\infty.
\]
The coefficient of $V(j)$ is positive by \cref{eq:inverse-moment-condition}
and $p_1^j\le p_1^{j_0}$.
Since $\Pr_{\xi,j}(Z_1=j)=p_1^j$,
\[
 \E_j^{(q)}[m_0^vV(Z_1)]
 =\E^{(q)}[m_0^vp_1^j]V(j)+\E_j^{(q)}[m_0^vV(Z_1); Z_1>j]
 \le V(j).
\]
Only finitely many values have changed, so $V(j)\le Cj^{-v}$.
Using \cref{eq:first-generation-inverse-moment}, we obtain by induction
\[
 \E_j^{(q)}W_{n+1}^{-v}
 =\E_j^{(q)}[m_0^v\E_{Z_1}^{(q)}W_n^{-v}]
 \le\E_j^{(q)}[m_0^vV(Z_1)]\le V(j).
\]
By Fatou's lemma and $W_n\to W$ almost surely under $\P_j^{(q)}$,
\[
 \E_j^{(q)}W^{-v}\le\liminf_{n\to\infty}\E_j^{(q)}W_n^{-v}
 \le Cj^{-v}.\qedhere
\]
\end{proof}

\subsection{Martingale increments and logarithmic approximation}

To approximate $\log W_n$ by $\log W_k$ for $k\le n$, we first estimate
$W_n-W_k$ in $L^p$. For related estimates under tilts proportional to
$m_0^\lambda$ with $\lambda\ge 0$, see Grama, Liu and Miqueu
\cite[Lemma~3.3]{GLMcramer} and Jiang and Vidyashankar
\cite[proof of Proposition~4.1, (53)--(55)]{JiangVidyashankar2026}.
Here we need uniformity in $q$ under \cref{eq:tilted-environment-law}.

\begin{lemma}
\label{lem:martingale}
Suppose \cref{ass:joint-moment} holds.
Let $K=[a,b]$ with $0\le a\le b<\infty$.
For each fixed initial population $j$, there are $C_j<\infty$ and $0<\rho<1$ such that
\begin{equation}\label{eq:positive-moment-bounds}
 \sup_{q\in K, n\ge 0}\E_j^{(q)}W_n^p\le C_j,
 \qquad \sup_{q\in K}\E_j^{(q)}|W_n-W_k|^p\le C_j\rho^k
 \quad(n\ge k),
\end{equation}
also for $n=\infty$. Moreover, for each $q\in K$ and each finite $n\ge 0$,
\[
 \E_j^{(q)}W=j, \qquad W_n=\E_j^{(q)}[W\mid\B_n].
\]
\end{lemma}

\begin{proof}
Note that \[
W_{n+1}-W_n
=\frac1{\Pi_n}
\sum_{i=1}^{Z_n}
\left(\frac{N_{n,i}}{m_n}-1\right),
\]
By the von Bahr--Esseen inequality,
\[
\begin{aligned}
\mathbb E_1^{(q)}
[|W_{n+1}-W_n|^p\mid\mathcal F_n]
\leq
\frac{C_pZ_n}{\Pi_n^p}
\mathbf E_{\xi,1}
\left|\frac{N_{n,1}}{m_n}-1\right|^p.
\end{aligned}
\]
Since \[
\mathbf E_{\xi,1}Z_n=\Pi_n,
\]
we have
\[
\begin{aligned}
\mathbb E_1^{(q)}|W_{n+1}-W_n|^p
&\leq C_p\mathbb E^{(q)}
\left[\Pi_n^{1-p}
\mathbf E_{\xi,1}
\left|\frac{N_{n,1}}{m_n}-1\right|^p\right]\\
&=C_p\left(\mathbb E^{(q)}m_0^{1-p}\right)^n
\mathbb E_1^{(q)}
\left|\frac{Z_1}{m_0}-1\right|^p.
\end{aligned}
\]

By \cref{eq:mixed-moment} and $m_0\ge 1$,
\[
 \sup_{q\in K}\E_1^{(q)}\left|\frac{Z_1}{m_0}-1\right|^p
 \le\frac{\E_1|Z_1/m_0-1|^p}{\E[m_0^{-b}]}<\infty.
\]
Since $\P(m_0>1)>0$, continuity in $q$ and compactness of $K$ give
\[
 \rho:=\sup_{q\in K}\E^{(q)}m_0^{1-p}<1.
\]
Applying Minkowski's inequality to the $j$ families and then to the
increments, we obtain, for $n>k$,
\[
 \|W_n-W_k\|_{L^p(\P_j^{(q)})}
 \le j\sum_{\ell=k}^{n-1}
 \|W_{\ell+1}-W_\ell\|_{L^p(\P_1^{(q)})}
 \le \frac{Cj}{1-\rho^{1/p}}\,\rho^{k/p}.
\]
Taking $k=0$ and using $W_0=j$ gives the first bound in
\cref{eq:positive-moment-bounds}. Fatou's lemma extends both bounds to $n=\infty$.
Thus $W_n\to W$ in $L^p$ and hence in $L^1$. Since $\B_n\subset\F_n$
and $W_n$ is $\B_n$-measurable, the martingale property gives
\[
 \E_j^{(q)}[W\mid\B_n]=\lim_{k\to\infty}\E_j^{(q)}[W_k\mid\B_n]=W_n
 \quad\text{in }L^1, \qquad \E_j^{(q)}W=j.\qedhere
\]
\end{proof}

We now bound the error in replacing $\log W_\ell$ by $\log W_k$
under the weights $W_\ell^{-q}$ and $W_k^{-q}$.

\begin{lemma}\label{lem:weighted-freezing}
Suppose \cref{ass:joint-moment} holds.
Fix $j\ge 1$ and let $K=[a,b]$ with $0\le a\le b<\infty$.
Suppose that for some $v>b$,
\begin{equation}\label{eq:freezing-moment-condition}
 \sup_{q\in K, \,n\in\N}\E_j^{(q)}W_n^{-v}<\infty.
\end{equation}
Then there are $C_j, c_j>0$ and $0<A_0\le 1$ such that for $0<\epsilon\le 1$,
$k\in\N$ and $\ell\ge k$,
\begin{equation}\label{eq:weighted-freezing}
 \sup_{q\in K}\E_j^{(q)}[W_\ell^{-q}+W_k^{-q};
 |\log W_\ell-\log W_k|>\epsilon]
 \le C_j\epsilon^{-A_0}\e^{-c_jk},
\end{equation}
where we allow $\ell=\infty$ and put $W_\infty=W$.
Moreover, with the same constants,
\begin{equation}\label{eq:inverse-moment-error}
 \sup_{q\in K}\E_j^{(q)}|W^{-q}-W_k^{-q}|
 \le C_j\e^{-c_jk}.
\end{equation}
The constants may depend on $j$, $K$ and $v$, but are independent of
$q$, $k$, $\ell$ and $\epsilon$.
\end{lemma}

\begin{proof}
With $\rho$ as in \cref{eq:positive-moment-bounds}, put
\[
 A_0=\min\left\{1, \frac{p(v-b)}{p+v}\right\}>0, \qquad
 c_j=-\frac{A_0}{p}\log\rho>0.
\]
We first show that for $k\le\ell\le\infty$,
\begin{equation}\label{eq:weighted-log-moment}
 \sup_{q\in K}\E_j^{(q)}
 [(W_\ell^{-q}+W_k^{-q})|\log W_\ell-\log W_k|^{A_0}]
 \le C_j\rho^{kA_0/p}.
\end{equation}
Put $x=\min\{W_k, W_\ell\}$.
By \cref{eq:freezing-moment-condition}, using Fatou's lemma if $\ell=\infty$,
\[
 \E_j^{(q)}x^{-v}\le \E_j^{(q)}[W_k^{-v}+W_\ell^{-v}]\le C_j
 \qquad(q\in K).
\]
Thus $x>0$ almost surely under each $\P_j^{(q)}$. Since
$|\log W_\ell-\log W_k|\le |W_\ell-W_k|/x$, we have
\[
 (W_\ell^{-q}+W_k^{-q})|\log W_\ell-\log W_k|^{A_0}
 \le 2x^{-q-A_0}|W_\ell-W_k|^{A_0}.
\]
By the choice of $A_0$,
\[
 \frac{A_0}{p}+\frac{q+A_0}{v}\le 1\qquad(q\in K).
\]
H\"older's inequality and \cref{eq:positive-moment-bounds} yield
\[
 \E_j^{(q)}[x^{-q-A_0}|W_\ell-W_k|^{A_0}]
 \le \bigl(\E_j^{(q)}x^{-v}\bigr)^{(q+A_0)/v}
     \bigl(\E_j^{(q)}|W_\ell-W_k|^p\bigr)^{A_0/p}
 \le C_j\rho^{kA_0/p}.
\]
This proves \cref{eq:weighted-log-moment}. By Markov's inequality  we have
\cref{eq:weighted-freezing}. Since $1-\e^{-u}\le u^{A_0}$ for $u\ge 0$,
\[
 |W_\ell^{-q}-W_k^{-q}|
 =x^{-q}\bigl(1-\e^{-q|\log W_\ell-\log W_k|}\bigr)
 \le b^{A_0}x^{-q}|\log W_\ell-\log W_k|^{A_0}.
\]
Applying \cref{eq:weighted-log-moment} with $\ell=\infty$ gives
\cref{eq:inverse-moment-error}, after increasing $C_j$ if necessary.
\end{proof}

\subsection{Tilted harmonic moments and the critical parameter}

We now consider $B(q)$ and $h_q(1)$, defined in~\cref{subsec:main-results}, as $q\uparrow r$. Since
\[
 \E^{(r)}[m_0^rp_1]=1,
\]
we cannot apply \cref{lem:inverse-moments} at $q=v=r$ with $j_0=1$.
For $j_0=2$, the strict inequality $\E[p_1^2]<\E[p_1]$ in
\cref{lem:critical-root} allows us to choose $v>r$ uniformly for $q$
in a neighborhood of $r$.

\begin{remark}\label{rem:first-exit-identity}
For $0<q<r$, the identity in \cref{eq:critical-pole} is the special
case of the first-exit formula of
Gonz\'alez et al.\ \cite[v1, Lemma~3.23, equation~(3.53)]{GMPV2026}
with one ancestor and no immigration. We give a direct proof below.
\end{remark}

\pagebreak[3]
\begin{lemma}\label{lem:critical-moments}
Suppose \cref{ass:joint-moment} holds.
For some $0<\epsilon<r/2$, let
$I=[0,r+2\epsilon]$. If $K=[a,b]\subset I$, $b-a\le4\epsilon$ and
$v=b+\epsilon$, then
\begin{equation}\label{eq:uniform-negative-moments}
 \sup_{q\in K, j\ge 2, n\ge 0}\E_j^{(q)}W_n^{-v}<\infty,
 \qquad \sup_{q\in K, j\ge 2}\E_j^{(q)}W^{-v}<\infty.
\end{equation}
The functions $q\mapsto h_q(j)$, $j\ge2$, and $B$ are continuous on $I$,
and $\inf_I B>0$. For $0\le q<r$,
\begin{equation}\label{eq:critical-pole}
 h_q(1)=\frac{B(q)}{\E[m_0^{-q}]-\E[p_1]}, \qquad
 h_q(1)\sim\frac{B(r)}{\E[p_1]\theta_r(r-q)}\quad(q\uparrow r).
\end{equation}
For each fixed $j\ge2$, there exist $C_j,c_j>0$ such that for all $k\in\N$,
\begin{equation}\label{eq:harmonic-moment-approximation}
 \sup_{q\in I}\left|\E_j^{(q)}W_k^{-q}-h_q(j)\right|
 \le\sup_{q\in I}\E_j^{(q)}|W_k^{-q}-W^{-q}|
 \le C_j\e^{-c_jk}.
\end{equation}
\end{lemma}

\begin{proof}
Take $0<\epsilon<\min\{r/2,\delta/5\}$. For $q\in K$,
$v-q\le v-a\le5\epsilon<\delta$. By \cref{eq:tilted-environment-law} and $m_0\ge1$,
\[
 \sup_{q\in K}\E^{(q)}[p_1^2m_0^v]
 \le\frac{\E[p_1^2m_0^{5\epsilon}]}{\E[m_0^{-(r+2\epsilon)}]}
 \longrightarrow\frac{\E[p_1^2]}{\E[p_1]}<1
 \qquad(\epsilon\downarrow0).
\]
Here we used dominated convergence ($\E m_0^\delta<\infty$) and \cref{lem:critical-root}.
The bound is independent of $K$, so for sufficiently small $\epsilon$,
\cref{lem:inverse-moments} with $j_0=2$ gives \cref{eq:uniform-negative-moments}.

Fix $j\ge2$ and cover $I$ by finitely many such intervals $K$.
Since $v>b$, \cref{eq:inverse-moment-error} applies on each $K$.
Taking the largest prefactor and the smallest decay rate gives
\cref{eq:harmonic-moment-approximation}.
Thus, by \cref{eq:finite-change-of-measure},
\[
 \frac{\E_j Z_k^{-q}}{\E[m_0^{-q}]^k}
 =\E_j^{(q)}W_k^{-q}\xrightarrow[k\to\infty]{}h_q(j)
 \qquad\text{uniformly on }I.
\]
Since $Z_k,m_0\ge1$, dominated convergence gives continuity of each ratio
in $q$. Hence $q\mapsto h_q(j)$ is continuous on $I$.
On each $K$, $W^{-q}\le1+W^{-v}$. Hence \cref{eq:uniform-negative-moments}
and the finite cover give $0<h_q(j)\le C$ uniformly in $q\in I$ and $j\ge2$.
Since $\sum_{j\ge2}\E[p_j]=1-\E[p_1]>0$, the series in
\cref{eq:critical-constants} converges uniformly on $I$.
Thus $B$ is continuous and strictly positive on $I$, so $\inf_I B>0$.

For $0<q<r$, \cref{eq:tilted-environment-law,eq:critical-root} give
$\E^{(q)}[p_1m_0^q]=\E[p_1]/\E[m_0^{-q}]<1$.
Hence \cref{lem:inverse-moments} with $K=\{q\}$, $v=q$ and $j_0=1$
gives $h_q(1)<\infty$. Conditioning on $\B_1$ and using the branching
property and \cref{eq:finite-change-of-measure}, we obtain
\[
 h_q(1)=\E_1^{(q)}[m_0^q h_q(Z_1)]
 =\frac{\E_1[h_q(Z_1)]}{\E[m_0^{-q}]}
 =\frac{\E[p_1]h_q(1)+B(q)}{\E[m_0^{-q}]}.
\]
Rearranging gives the identity in \cref{eq:critical-pole}.
It also holds at $q=0$ since $h_0(1)=1$ and $B(0)=1-\E[p_1]$.
Finally, by \cref{eq:critical-root,eq:tilt-derivatives},
$\E[m_0^{-q}]-\E[p_1]\sim\E[p_1]\theta_r(r-q)$ as $q\uparrow r$.
Together with $B(q)\to B(r)>0$, this proves the asymptotic in \cref{eq:critical-pole}.
\end{proof}

\section{Local estimates for the descendants after a split}\label{sec:local-estimates}

In this section, we establish local estimates for the population size
after the first split. In view of the decomposition
\[
 \log Z_\ell=S_\ell+\log W_\ell,
\]
we first derive local estimates for $S_\ell$ under the tilted law
and then extend them to $\log Z_\ell$.

\subsection{The tilted environmental sum}

Stone \cite[Theorem~2, equation~(2.15)]{Stone1967} extended his local limit
theorem \cite{Stone} to exponential tilts.
We use Stone's uniformity in the tilt parameter and in bounded interval
widths, including zero (cf.\ \cite[Theorem~1(I)]{BorMog06} for triangular
arrays with widths in a compact subinterval of $(0,\infty)$).

\begin{lemma}\label{lem:tilted-interval}
Suppose \cref{ass:nonlattice} holds and $\E m_0^\delta<\infty$
for some $\delta>0$. Fix $b>0$ and put $K=[0,b]$.
For the random walk in \cref{eq:random-walk}, put
\[
 Y_{\ell,q}=S_\ell-\ell\theta_q=\sum_{i=0}^{\ell-1}(X_i-\theta_q).
\]
Then, for every fixed $d>0$,
\begin{equation}\label{eq:interval-local-limit}
 \sup_{q\in K, z\in\R}\left|
 \sqrt\ell\,\P^{(q)}(z-d<Y_{\ell,q}\le z)
 -\frac{d}{\sigma_q}\phi\left(\frac{z}{\sigma_q\sqrt\ell}\right)
 \right|\longrightarrow 0,\qquad \ell\to\infty.
\end{equation}
\end{lemma}

\begin{proof}
We take the law of $X_0$ under $\P^{(b)}$ as the reference law in Stone's theorem.
It is non-lattice by \cref{ass:nonlattice} and
\cref{eq:tilted-environment-law}. Since $X_0\ge 0$,
\[
 \E^{(b)}\e^{(b+\delta)|X_0|}=\frac{\E m_0^\delta}{\E[m_0^{-b}]}<\infty, \qquad
 \frac{\dif\nu_0^{(q)}}{\dif\nu_0^{(b)}}(\xi_0)=
 \frac{\e^{(b-q)X_0}}{\E^{(b)}\e^{(b-q)X_0}}.
\]
In Stone's notation we take $s=b-q$ and $x=\ell\theta_q+u$.
Since $s\in[0,b]\subset(-b-\delta,b+\delta)$, we obtain, uniformly for
$q\in K$ and $u\in\R$,
\begin{equation}\label{eq:00}
 \sqrt\ell\,\P^{(q)}(|Y_{\ell,q}-u|\le h/2)
 =\frac{h}{\sigma_q}\phi\left(\frac{u}{\sigma_q\sqrt\ell}\right)+o(1)
 \quad(h\in\{0,d\}),\qquad \ell\to\infty.
\end{equation}
Taking $h=0$ gives
\begin{equation}\label{eq:uniform-point-mass}
 \sup_{q\in K,\,u\in\R}\sqrt\ell\,\P^{(q)}(Y_{\ell,q}=u)=o(1),\qquad \ell\to\infty.
\end{equation}
Taking $h=d$ and $u=z-d/2$ in \cref{eq:00} gives the estimate for $[z-d,z]$.
By \cref{eq:uniform-point-mass} with $u=z-d$, replacing $[z-d,z]$ by
$(z-d,z]$ changes the scaled probability by $o(1)$ uniformly in $q$ and $z$.
Since $\inf_{q\in K}\sigma_q>0$ by continuity, \cref{eq:interval-local-limit} follows from
\[
 \left|\phi\left(\frac{z-d/2}{\sigma_q\sqrt\ell}\right)
       -\phi\left(\frac{z}{\sigma_q\sqrt\ell}\right)\right|
 \le\frac{d\|\phi'\|_\infty}{2\sigma_q\sqrt\ell}.\qedhere
\]
\end{proof}

\begin{lemma}\label{lem:tilted-local-limit}
Under the hypotheses of \cref{lem:tilted-interval}, put
\[
 K_{\ell,q}(z)=q\sqrt\ell\,
 \E^{(q)}[\e^{q(Y_{\ell,q}-z)};Y_{\ell,q}\le z],
 \qquad 0<q\le b,\quad z\in\R,\quad \ell\ge1.
\]
These quantities are uniformly bounded. As $\ell\to\infty$ and
$q\sqrt\ell\to\infty$, uniformly for $0<q\le b$,
\begin{equation}\label{eq:exponential-kernel}
 \sup_{z\in\R}\left|K_{\ell,q}(z)
 -\frac{1}{\sigma_q}\phi\left(\frac{z}{\sigma_q\sqrt\ell}\right)\right|
 \longrightarrow0.
\end{equation}
\end{lemma}

\begin{proof}
Fix $d>0$ and partition $(-\infty,z]$ into intervals of length $d$.
Write
\[
 U_{\ell,q,d}(z)=q\sum_{i=0}^\infty \e^{-qdi}\sqrt\ell\,
 \P^{(q)}\bigl(z-(i+1)d<Y_{\ell,q}\le z-id\bigr).
\]
Bounding the exponential weight by its values at the two endpoints gives
\begin{equation}\label{eq:kernel-sandwich}
 \e^{-qd}U_{\ell,q,d}(z)\le K_{\ell,q}(z)\le U_{\ell,q,d}(z).
\end{equation}
For $d=1$, \cref{eq:interval-local-limit} bounds the scaled interval
probabilities uniformly, including the finitely many small $\ell$.
Hence $K_{\ell,q}(z)\le Cq/(1-\e^{-q})$, which is bounded for $0<q\le b$.

For fixed $d>0$, let $\eta_\ell(d)$ denote the supremum in
\cref{eq:interval-local-limit}. 
Since $\inf_{q\in[0,b]}\sigma_q>0$ and $\phi'$ is bounded, we obtain
\begin{equation}\label{eq:kernel-sum-estimate}
 \begin{aligned}
 \left|U_{\ell,q,d}(z)-
 \frac{qd}{1-\e^{-qd}}\,\frac{1}{\sigma_q}
 \phi\left(\frac{z}{\sigma_q\sqrt\ell}\right)\right|
 &\le \frac{q\eta_\ell(d)}{1-\e^{-qd}}
      +\frac{Cqd^2}{\sqrt\ell}\sum_{i=0}^\infty i\e^{-qdi}\\
 &\le C_d\left(\eta_\ell(d)+\frac{1}{q\sqrt\ell}\right).
 \end{aligned}
\end{equation}
Here $C_d$ is independent of $q,\ell,z$. The last bound follows from
$\sum_{i\ge0}i\e^{-qdi}=\e^{-qd}/(1-\e^{-qd})^2$.
For each fixed $d$ the right-hand side tends to zero under the stated
conditions. Both $qd/(1-\e^{-qd})$ and $qd/(\e^{qd}-1)$ converge to $1$
uniformly in $0<q\le b$ as $d\downarrow0$. Taking first $\ell\to\infty$
and then $d\downarrow0$ in \cref{eq:kernel-sandwich,eq:kernel-sum-estimate}, we obtain
  \cref{eq:exponential-kernel}.
\end{proof}

\subsection{The population after the first split}

To pass from $S_\ell$ to $\log Z_\ell$, we combine the local estimates in
\cref{lem:tilted-local-limit} with the weighted error bound in
\cref{eq:weighted-freezing}.

For $\ell\ge 0$ and $t\in\R$, put
\begin{equation}\label{eq:post-split-probability}
 B_\ell(t)=\P_1(Z_1\ge 2, \,Z_{\ell+1}\le\e^t)
 =\sum_{j\ge 2}\E[p_j]\P_j(Z_\ell\le\e^t).
\end{equation}
The second equality follows by conditioning on $Z_1$, since the future environment
is independent of $\B_1$.

\begin{proposition}\label{prop:post-split-estimates}
Suppose \cref{ass:joint-moment,ass:nonlattice} hold.
Let $\epsilon$ be as in \cref{lem:critical-moments}.
For every fixed $A>0$, as $\ell\to\infty$ and $q\sqrt\ell\to\infty$,
\begin{equation}\label{eq:post-split-asymptotic}
 B_\ell(\ell\theta_q+y)
 \sim \frac{B(q)}{q\sigma_q\sqrt\ell}
       \phi\left(\frac{y}{\sigma_q\sqrt\ell}\right)
       \E[m_0^{-q}]^\ell\e^{q(\ell\theta_q+y)}
\end{equation}
uniformly for $0<q\le r+2\epsilon$ and $|y|\le A\sqrt\ell$.
Moreover, there exists $C>0$ such that for all $0<q\le r+2\epsilon$,
$\ell\ge0$ and $t\in\R$,
\begin{equation}\label{eq:post-split-bound}
 B_\ell(t)\le \frac{C}{q\sqrt{\ell+1}}\E[m_0^{-q}]^\ell\e^{qt}.
\end{equation}
\end{proposition}
\begin{proof}
Cover $I=[0,r+2\epsilon]$ by finitely many intervals $K=[a,b]$ of
positive length at most $4\epsilon$. It suffices to prove both estimates
on each such interval. Fix $K$, put $v=b+\epsilon$ and take
$q\in K$ with $q>0$. For $j\ge2$ and $\ell\ge0$,
\cref{eq:log-population-decomposition,eq:finite-change-of-measure} give
\begin{equation}\label{eq:normalized-population}
 L_{\ell,j,q}(t):=\frac{\P_j(Z_\ell\le\e^t)}{\E[m_0^{-q}]^\ell\e^{qt}}
 =\E_j^{(q)}[\e^{q(S_\ell-t)}; S_\ell+\log W_\ell\le t].
\end{equation}

\medskip
\textbf{Step 1. Conditioning on $\B_k$.}\quad
Fix $j\ge 2$ and, for large $\ell$, put
\[
 k=\lceil(\log\ell)^2\rceil, \qquad
 H=t-\log Z_k-(\ell-k)\theta_q.
\]
To condition on $\B_k$, we first replace $\log W_\ell$ by $\log W_k$.
Let $U=\e^{q(S_\ell-t)}$ and set
\[
 D=\{|\log W_\ell-\log W_k|>\ell^{-1}\}, \qquad
 F=\{Z_\ell\le\e^t\}, \qquad
 F_\pm=\{S_\ell+\log W_k\le t\pm\ell^{-1}\}.
\]
Since $F_-\cap D^c\subseteq F\cap D^c\subseteq F_+\cap D^c$ and $U\ge0$,
\cref{eq:normalized-population} gives
\[
 \E_j^{(q)}[U; F_-]-\E_j^{(q)}[U; F_-\cap D]
 \le L_{\ell,j,q}(t)
 \le \E_j^{(q)}[U; F_+]+\E_j^{(q)}[U; F\cap D].
\]
To bound the two error terms, we use
\[
 U\le\e^{-q/\ell}W_k^{-q}\le W_k^{-q}\quad\text{on }F_-,
 \qquad U\le W_\ell^{-q}\quad\text{on }F.
\]
Since $v>b$, \cref{eq:uniform-negative-moments} allows us to use
\cref{eq:weighted-freezing} on $K$. After multiplication by $q\sqrt{\ell-k}$,
each error term is bounded, for all sufficiently large $\ell$, by
\[
 b\sqrt{\ell-k}\,\sup_{q\in K}\E_j^{(q)}
 [W_k^{-q}+W_\ell^{-q}; D]
 \le C_j\ell^{A_0+1/2}\e^{-c_jk}\le\ell^{-1}.
\]

Under $\P_j^{(q)}$, the centered increment $S_\ell-S_k-(\ell-k)\theta_q$
is independent of $\B_k$ and has the law of $Y_{\ell-k,q}$ under $\P^{(q)}$. Since
\[
 S_\ell+\log W_k-t=\bigl(S_\ell-S_k-(\ell-k)\theta_q\bigr)-H,
\]
conditioning on $\B_k$ and using the kernel of \cref{lem:tilted-local-limit} gives
\[
 q\sqrt{\ell-k}\,\E_j^{(q)}\!\left[
 U\1_{F_\pm}
 \,\middle|\,\B_k\right]
 =\e^{\pm q/\ell}W_k^{-q}K_{\ell-k,q}(H\pm\ell^{-1}).
\]
Taking expectations and using the error bound gives, uniformly for
$q\in K\cap(0,\infty)$ and $t\in\R$,
\begin{equation}\label{eq:frozen-population-bounds}
 \begin{aligned}
 q\sqrt{\ell-k}\,L_{\ell,j,q}(t)
 &\ge\e^{-q/\ell}\E_j^{(q)}[W_k^{-q}K_{\ell-k,q}(H-\ell^{-1})]-\ell^{-1}, \\
 q\sqrt{\ell-k}\,L_{\ell,j,q}(t)
 &\le\e^{q/\ell}\E_j^{(q)}[W_k^{-q}K_{\ell-k,q}(H+\ell^{-1})]+\ell^{-1}.
 \end{aligned}
\end{equation}

\medskip
\textbf{Step 2. Uniform bound.}\quad
By \cref{eq:uniform-negative-moments},
$\E_j^{(q)}W_k^{-q}\le 1+\E_j^{(q)}W_k^{-v}\le C$.
The threshold for $\ell$ in \cref{eq:frozen-population-bounds} may depend on $j$.
We therefore take $j=2$ first.
The uniform bound on $K_{\ell-k,q}$ in \cref{lem:tilted-local-limit}
and the upper bound in \cref{eq:frozen-population-bounds} give
\[
 q\sqrt{\ell-k}\,L_{\ell,2,q}(t)
 \le C\E_2^{(q)}W_k^{-q}+\ell^{-1}\le C
\]
for all sufficiently large $\ell$. Since $\ell-k\sim\ell$, we obtain
$L_{\ell,2,q}(t)\le C/(q\sqrt\ell)$.
For the finitely many remaining $\ell$, including zero, use $q\le b$
and $L_{\ell,2,q}(t)\le\E_2^{(q)}W_\ell^{-q}\le C$ by
\cref{eq:normalized-population}.
For $j\ge 2$, retaining only the first two ancestral families in the same environment gives
\begin{equation}\label{eq:normalized-population-bound}
 \P_j(Z_\ell\le\e^t)\le\P_2(Z_\ell\le\e^t), \qquad
 L_{\ell,j,q}(t)\le L_{\ell,2,q}(t)\le\frac C{q\sqrt{\ell+1}}
 \quad(\ell\ge 0,\ t\in\R).
\end{equation}
Summing \cref{eq:normalized-population-bound} over $j\ge 2$ with weights $\E[p_j]$
and using \cref{eq:post-split-probability,eq:normalized-population} yields \cref{eq:post-split-bound}.

\pagebreak[3]
\medskip
\textbf{Step 3. Asymptotics in the central region.}\quad
Fix $j\ge2$ and $A>0$. Set $t=\ell\theta_q+y$ and consider any sequence
with $q\in K$, $|y|\le A\sqrt\ell$, $\ell\to\infty$ and $q\sqrt\ell\to\infty$.

Put $G_\ell=\{\log Z_k\le\ell^{1/4}\}$. Jensen's inequality gives
$\E[m_0^{-q}]\ge\e^{-q\mu}$ and, by conditioning on the environment,
$\E_j\log Z_k\le\E\log(j\Pi_k)=\log j+k\mu$.
Since $k=o(\ell^{1/4})$, \cref{eq:finite-change-of-measure} and Markov's
inequality give, for all sufficiently large $\ell$,
\[
 \begin{aligned}
 \E_j^{(q)}[W_k^{-q};G_\ell^c]
 &=\frac{\E_j[Z_k^{-q};G_\ell^c]}{\E[m_0^{-q}]^k}
 \le \e^{-q(\ell^{1/4}-k\mu)}\P_j(G_\ell^c)\\
 &\le\frac{\log j+k\mu}{\ell^{1/4}}=o(1)
 \end{aligned}
\]
uniformly in $q$.

On $G_\ell$, $H=y+k\theta_q-\log Z_k=y+O(\ell^{1/4})$.
Since $\ell-k\sim\ell$ and $\inf_{q\in I}\sigma_q>0$,
\[
 \frac{H\pm\ell^{-1}}{\sigma_q\sqrt{\ell-k}}
 =\frac{y}{\sigma_q\sqrt\ell}+o(1)
 \qquad (|y|\le A\sqrt\ell).
\]
As $q\sqrt{\ell-k}\to\infty$, \cref{eq:exponential-kernel} and the uniform
continuity of $\phi$ give, uniformly on $G_\ell$,
\[
 K_{\ell-k,q}(H\pm\ell^{-1})
 =\frac{1}{\sigma_q}\phi\left(\frac{y}{\sigma_q\sqrt\ell}\right)+o(1).
\]
By \cref{lem:tilted-local-limit}, the kernel is uniformly bounded on $G_\ell^c$.
Using the tail estimate above, $\E_j^{(q)}W_k^{-q}\le C$ and
\cref{eq:harmonic-moment-approximation}, we obtain for either sign
\[
 \E_j^{(q)}[W_k^{-q}K_{\ell-k,q}(H\pm\ell^{-1})]
 =\frac{h_q(j)}{\sigma_q}\phi\left(\frac{y}{\sigma_q\sqrt\ell}\right)+o(1).
\]
Since $\e^{\pm q/\ell}\to1$ and $\ell-k\sim\ell$,
\cref{eq:frozen-population-bounds} gives the same expansion for
$q\sqrt\ell\,L_{\ell,j,q}(t)$.

By \cref{eq:uniform-negative-moments,eq:normalized-population-bound}, the error
is bounded independently of $j$, $q$, $\ell$ and $y$. We may therefore
sum over $j\ge2$ with weights $\E[p_j]$ by dominated convergence.
Using \cref{eq:critical-constants,eq:post-split-probability,eq:normalized-population}
and the finite cover of $I$, we obtain
\[
 \frac{q\sqrt\ell\,B_\ell(t)}{\E[m_0^{-q}]^\ell\e^{qt}}
 =\frac{B(q)}{\sigma_q}\phi\left(\frac{y}{\sigma_q\sqrt\ell}\right)+o(1)
\]
uniformly in the stated range. Since $\inf_I B>0$ and $\sigma_q$ is bounded
above and away from zero on $I$, the leading term is bounded away from zero
for $|y|\le A\sqrt\ell$. This proves \cref{eq:post-split-asymptotic}.
\end{proof}

\section{Proofs of the main theorems}\label{sec:main-proofs}

Conditioning on the first split and using \cref{eq:post-split-probability},
we obtain, for $n\ge 1$ and $t\ge 0$,
\begin{equation}\label{eq:first-split-sum}
 \P_1(Z_n\le\e^t)=\E[p_1]^n+
 \sum_{k=0}^{n-1}\E[p_1]^k B_{n-k-1}(t).
\end{equation}
The first term corresponds to $\tau>n$ and the summand indexed by $k$
to $\tau=k+1$. Both proofs use this representation and the estimates in
\cref{prop:post-split-estimates}.

Throughout this section, take $\epsilon$ and $I=[0,r+2\epsilon]$
as in \cref{lem:critical-moments}.

\subsection{Proof of \texorpdfstring{\cref{thm:critical-window}}{Theorem 1.1}}

In this proof we restrict the tilts to
$J=[r-2\epsilon,r+2\epsilon]\subset(0,\infty)$. Thus $q\sqrt\ell\to\infty$
uniformly on $J$ as $\ell\to\infty$, and the factor $1/q$ in
\cref{eq:post-split-bound} can be absorbed into the constant.
We use \cref{eq:post-split-asymptotic} near $\ell=t_n/\theta_r$ and \cref{eq:post-split-bound} in the tails.
For a similar Riemann sum for random walks, see Borovkov and Borovkov
\cite[arXiv version, proof of Lemma~2.1, (2.18)]{BorBor14}.

\textbf{Step 1. A bound for all $\ell$.}\quad
Put $\Lambda(q)=\log\E[m_0^{-q}]$ for $q\in J$.
By \cref{eq:critical-root}, for $t>0$ and $\ell\ge 0$,
\begin{equation}\label{eq:critical-summand}
 F_\ell(t):=\frac{B_\ell(t)}{\E[p_1]^\ell\e^{rt}}
 =\frac{B_\ell(t)}{\E[m_0^{-q}]^\ell\e^{qt}}\,
   \exp\{\ell[\Lambda(q)-\Lambda(r)]+(q-r)t\}.
\end{equation}
For this bound, let
\[
 w=w_{\ell,t}:=\frac{\ell-t/\theta_r}{\sqrt t}, \qquad
 q=r+\frac{\operatorname{sgn}(w)}{\sqrt t}.
\]
For large $t$, $q\in J$ and $(q-r)(t-\ell\theta_r)=-\theta_r|w|$.
With $D=\tfrac12\max_{s\in J}\sigma_s^2$, Taylor's formula at $r$ and
\cref{eq:tilt-derivatives,eq:post-split-bound,eq:critical-summand} give
\[
 \sqrt t\,F_\ell(t)
 \le C\sqrt{\frac{t}{\ell+1}}\,
       \exp\{-\theta_r|w|+D\ell/t\}.
\]
Since $t=\ell\theta_r-\theta_r w\sqrt t$, for $t\ge(2D/\theta_r)^2$ we have
\[
 \sqrt t\le\sqrt{\ell\theta_r}+\theta_r|w|, \qquad
 \frac{D\ell}{t}=\frac{D}{\theta_r}+\frac{Dw}{\sqrt t}
 \le\frac{D}{\theta_r}+\frac{\theta_r}{2}|w|.
\]
Thus, for all sufficiently large $t$ and all $\ell\ge 0$,
\begin{equation}\label{eq:critical-summand-bound}
 \sqrt t\,F_\ell(t)\le C(1+|w|)\e^{-\theta_r|w|/2}
 \le C'\e^{-\theta_r|w|/4}.
\end{equation}

\medskip
\textbf{Step 2. Gaussian approximation.}\quad
Fix $A>0$. Uniformly for $|w|\le A$ as $t\to\infty$, we have
$\ell=t/\theta_r+w\sqrt t\sim t/\theta_r$ and
$y=t-\ell\theta_r=-\theta_r w\sqrt t=O_A(\sqrt\ell)$.
Thus we may apply \cref{eq:post-split-asymptotic} with $q=r$.
Since $\E[m_0^{-r}]=\E[p_1]$,
\cref{eq:critical-summand} gives
\begin{equation}\label{eq:critical-gaussian}
 \begin{aligned}
 \sqrt t\,F_\ell(t)
 &=\sqrt{\frac{t}{\ell}}\,\frac{B(r)}{r\sigma_r}
   \phi\left(\frac{-\theta_r w\sqrt t}{\sigma_r\sqrt\ell}\right)+o(1)\\
 &=\frac{B(r)\sqrt{\theta_r}}{r\sigma_r}
   \phi\left(\frac{\theta_r^{3/2}w}{\sigma_r}\right)+o(1).
 \end{aligned}
\end{equation}
The last equality follows uniformly for $|w|\le A$ from the symmetry
and uniform continuity of $\phi$.

\medskip

\textbf{Step 3. Summation.}\quad
For large $n$, \cref{eq:first-split-sum,eq:critical-summand} with
$t=t_n$ and $\ell=n-k-1$ give
\begin{equation}\label{eq:critical-split-sum}
 \frac{\P_1(Z_n\le\e^{t_n})}{\E[p_1]^n\e^{rt_n}}
 =\e^{-rt_n}+\frac{1}{\E[p_1]}\sum_{\ell=0}^{n-1}F_\ell(t_n).
\end{equation}
To integrate on the scale of $w$ in \cref{eq:critical-gaussian}, put
\[
 \ell_n(x)=\left\lfloor t_n/\theta_r+x\sqrt{t_n}\right\rfloor, \qquad
 I_n=\left[-\frac{\sqrt{t_n}}{\theta_r},\frac{n-t_n/\theta_r}{\sqrt{t_n}}\right).
\]
As $x$ ranges over $I_n$, each $\ell=0, \ldots, n-1$ occurs on an interval of length
$1/\sqrt{t_n}$. Hence
\begin{equation}\label{eq:critical-split-integral}
 \sum_{\ell=0}^{n-1}F_\ell(t_n)
 =\int_{I_n}\sqrt{t_n}\,F_{\ell_n(x)}(t_n)\,\dif x.
\end{equation}
Write $z$ for the limit of the right endpoint of $I_n$.
Under the hypotheses of \cref{eq:subthreshold-asymptotic}, we have
$z=+\infty$. Indeed, for $t_n\to\infty$,
\begin{equation}\label{eq:threshold-equivalence}
 \frac{n\theta_r-t_n}{\sqrt n}\to+\infty
 \quad\Longleftrightarrow\quad
 \frac{n-t_n/\theta_r}{\sqrt{t_n}}\to+\infty.
\end{equation}
Either condition implies $t_n<n\theta_r$ eventually. If $t_n\le n\theta_r/2$,
both quotients are bounded below by a positive multiple of $\sqrt n$.
If $n\theta_r/2<t_n<n\theta_r$, their ratio $\theta_r\sqrt{t_n/n}$ is
bounded above and away from zero.
If $t_n=n\theta_r+u\sqrt n+o(\sqrt n)$, then $t_n/n\to\theta_r$ and
\[
 \frac{n-t_n/\theta_r}{\sqrt{t_n}}
 =-\frac{u+o(1)}{\theta_r}\sqrt{\frac{n}{t_n}}
 \longrightarrow -\frac{u}{\theta_r^{3/2}}=z.
\]
Extend the integrand in \cref{eq:critical-split-integral} by zero outside $I_n$.
Since $|w_{\ell_n(x),t_n}-x|\le t_n^{-1/2}$ on $I_n$,
\cref{eq:critical-summand-bound} bounds the extended integrand by
$C\e^{-\theta_r|x|/4}$ for all large $n$. By \cref{eq:critical-gaussian},
it converges almost everywhere to
\[
 \frac{B(r)\sqrt{\theta_r}}{r\sigma_r}
 \phi\left(\frac{\theta_r^{3/2}x}{\sigma_r}\right)\1_{\{x<z\}}.
\]
Dominated convergence in \cref{eq:critical-split-integral} now gives
\[
 \sum_{\ell=0}^{n-1}F_\ell(t_n)
 \longrightarrow \frac{B(r)\sqrt{\theta_r}}{r\sigma_r}
 \int_{-\infty}^z\phi\left(\frac{\theta_r^{3/2}x}{\sigma_r}\right)\dif x
 =\frac{B(r)}{r\theta_r}\Phi\left(\frac{\theta_r^{3/2}z}{\sigma_r}\right).
\]
As $\e^{-rt_n}\to 0$, \cref{eq:critical-constants,eq:critical-split-sum} give the limit
$C_*\Phi(\theta_r^{3/2}z/\sigma_r)$, with $\Phi(+\infty)=1$.
This proves \cref{eq:subthreshold-asymptotic,eq:critical-window-limit}.
In particular, $\limsup t_n/n<\theta_r$ implies
$(n\theta_r-t_n)/\sqrt n\to+\infty$.\qed

\subsection{Proof of \texorpdfstring{\cref{thm:moving-tilt}}{Theorem 1.2}}

For all sufficiently large $n$, $\theta_r<t_n/n<\mu$. Since $\theta_q$
decreases continuously and strictly from $\mu$ to $\theta_r$ on $[0,r]$,
there is a unique $q_n\in(0,r)$ such that $\theta_{q_n}=t_n/n$.
By \cref{eq:tilt-derivatives},
\[
 \frac{t_n-n\theta_r}{\sqrt n}=\sqrt n\int_{q_n}^r\sigma_s^2\,\dif s,\qquad
 \frac{n\mu-t_n}{\sqrt n}=\sqrt n\int_0^{q_n}\sigma_s^2\,\dif s.
\]
Since $\sigma_s^2$ is bounded above and away from zero on $[0,r]$, the
two conditions on $(t_n)$ are equivalent to
$(r-q_n)\sqrt n\to+\infty$ and $q_n\sqrt n\to+\infty$, respectively.
By \cref{eq:critical-root,eq:tilt-derivatives}
and monotonicity of $\theta_s$,
\begin{equation}\label{eq:log-geometric-ratio}
 d_n:=\log\frac{\E[m_0^{-q_n}]}{\E[p_1]}
 =\int_{q_n}^r\theta_s\,\dif s,\qquad
 \theta_r(r-q_n)\le d_n\le\mu(r-q_n).
\end{equation}
In particular, $d_n\sqrt n\to+\infty$.
The weights $\E[p_1]^k\E[m_0^{-q_n}]^{n-k-1}$ are geometric in $k$ with ratio
$\e^{-d_n}=\E[p_1]/\E[m_0^{-q_n}]$. Thus the relevant scale for $k$ is $1/d_n=o(\sqrt n)$.

Let $A_n$ denote the right-hand side of
\cref{eq:moving-tilt-asymptotic}. By the identity for $h_{q_n}(1)$
in \cref{eq:critical-pole}, we obtain
\begin{equation}\label{eq:moving-tilt-main-term}
 A_n(1-\e^{-d_n})=
 \frac{B(q_n)\E[m_0^{-q_n}]^{n-1}\e^{q_n t_n}}{q_n\sigma_{q_n}\sqrt{2\pi n}}.
\end{equation}

Write $\pi_n(k)=(1-\e^{-d_n})\e^{-kd_n}$ for $k\ge0$. For $0\le k<n$, set
\[
 G_n(k)=\frac{q_n\sigma_{q_n}\sqrt{2\pi n}}{B(q_n)}
 \frac{B_{n-k-1}(t_n)}{\E[m_0^{-q_n}]^{n-k-1}\e^{q_n t_n}}.
\]
Set $G_n(k)=0$ for $k\ge n$. Since
$\pi_n(k)=\int_{kd_n}^{(k+1)d_n}\e^{-x}\,\dif x$,
\cref{eq:first-split-sum,eq:moving-tilt-main-term} give
\begin{equation}\label{eq:geometric-split-integral}
 \frac{\P_1(Z_n\le\e^{t_n})-\E[p_1]^n}{A_n}
 =\sum_{k\ge0}\pi_n(k)G_n(k)
 =\int_0^\infty \e^{-x}G_n(\lfloor x/d_n\rfloor)\,\dif x.
\end{equation}

Fix $x\ge0$ and put $k_n=\lfloor x/d_n\rfloor$ and $\ell_n=n-k_n-1$.
By \cref{eq:log-geometric-ratio}, $k_n=o(\sqrt n)$ and $\ell_n\sim n$.
Since $\theta_{q_n}\le\mu$,
\[
 t_n-\ell_n\theta_{q_n}=(k_n+1)\theta_{q_n}=o(\sqrt{\ell_n}).
\]
As $q_n\sqrt{\ell_n}\to\infty$ and $\inf_{q\in I}\sigma_q>0$,
\cref{eq:post-split-asymptotic} gives
\[
 G_n(k_n)
 =(1+o(1))\sqrt{\frac{n}{\ell_n}}
 \longrightarrow 1.
\]

The factor $q_n$ in $G_n(k)$ cancels the factor $1/q_n$ in
\cref{eq:post-split-bound}. Since $\inf_I B>0$ by \cref{lem:critical-moments}
and $\sup_{q\in I}\sigma_q<\infty$, we obtain, for $0\le k<n$,
\[
 0\le G_n(k)\le C\sqrt{\frac{n}{n-k}}
 =C\left(1+\frac{k}{\sqrt{n-k}(\sqrt n+\sqrt{n-k})}\right)
 \le C\left(1+\frac{k}{\sqrt n}\right).
\]
Thus, by \cref{eq:log-geometric-ratio}, for all large $n$ and all $x\ge0$,
\[
 \e^{-x}\left|G_n(\lfloor x/d_n\rfloor)-1\right|
 \le C\e^{-x}\left(1+\frac{x}{d_n\sqrt n}\right)
 \le C(1+x)\e^{-x}.
\]
Dominated convergence yields the weighted $L^1$ limit
\begin{equation}\label{eq:geometric-weighted-l1}
 \sum_{k\ge0}\pi_n(k)|G_n(k)-1|
 =\int_0^\infty \e^{-x}\left|G_n(\lfloor x/d_n\rfloor)-1\right|\,\dif x
 \longrightarrow0.
\end{equation}
Since $\sum_{k\ge0}\pi_n(k)=1$, the sum in \cref{eq:geometric-split-integral} tends to one.
For the term with no split, \cref{eq:log-geometric-ratio,eq:moving-tilt-main-term} give
\[
 \frac{\E[p_1]^n}{A_n}
 =\frac{q_n\sigma_{q_n}\sqrt{2\pi n}}{B(q_n)}
   \bigl(\E[m_0^{-q_n}]-\E[p_1]\bigr)\e^{-nd_n-q_n t_n}
 \le C\sqrt n\,\e^{-nd_n}\longrightarrow 0.
\]
Combining these limits in \cref{eq:geometric-split-integral} proves
\cref{eq:moving-tilt-asymptotic}.\qed

\subsection{Proof of \texorpdfstring{\cref{cor:first-split-time}}{Corollary 1.1}}

Since $p_0=0$ almost surely, $\{\tau>k\}=\{Z_k=1\}$ and
$\P_1(\tau>k)=\E[p_1]^k$. In particular, $\tau<\infty$ almost surely.
For $m\ge0$ and $t\ge0$, write
\[
 R_m(t)=\frac{\P_1(Z_m\le\e^t)}{\E[p_1]^m\e^{rt}}.
\]
By independence of the future environment and the branching property,
for $0\le k\le n$ and $t_n\ge0$ we have
\begin{equation}\label{eq:conditional-split-tail}
 \P_1(\tau>k\mid D_n)
 =\frac{\E[p_1]^k\P_1(Z_{n-k}\le\e^{t_n})}{\P_1(D_n)}
 =\frac{R_{n-k}(t_n)}{R_n(t_n)}.
\end{equation}
We use \cref{eq:critical-window-limit} with integer horizons $m_n\to\infty$.
If $(t_n-m_n\theta_r)/\sqrt{m_n}\to v\in\R$, then
$R_{m_n}(t_n)\to C_*\Phi(-v/\sigma_r)$. Indeed, the proof using
\cref{eq:critical-split-integral} applies unchanged, since the upper endpoint
$(m_n-t_n/\theta_r)/\sqrt{t_n}$ tends to $-v/\theta_r^{3/2}$.

\medskip
\noindent\textbf{(i) Below the critical window.}\quad
Fix $x\in\R$ and take
\[
 k_n=\left\lfloor n-\frac{t_n}{\theta_r}
            +x\frac{\sigma_r\sqrt{t_n}}{\theta_r^{3/2}}\right\rfloor,
 \qquad m_n=n-k_n.
\]
By \cref{eq:threshold-equivalence}, $(n-t_n/\theta_r)/\sqrt{t_n}\to+\infty$.
Thus $k_n\ge0$ eventually, while $m_n\sim t_n/\theta_r\to\infty$. Moreover,
\[
 \frac{t_n-m_n\theta_r}{\sqrt{m_n}}
 =x\sigma_r\sqrt{\frac{t_n}{\theta_r m_n}}+O(m_n^{-1/2})
 \longrightarrow x\sigma_r.
\]
Hence $R_{m_n}(t_n)\to C_*\Phi(-x)$, whereas
$R_n(t_n)\to C_*$ by \cref{eq:subthreshold-asymptotic}.
Since $\tau$ is integer-valued, \cref{eq:conditional-split-tail} gives
\[
 \P_1\!\left(\frac{\theta_r^{3/2}}{\sigma_r\sqrt{t_n}}
       \left(\tau-n+\frac{t_n}{\theta_r}\right)>x\,\middle|\,D_n\right)
 =\P_1(\tau>k_n\mid D_n)\longrightarrow\Phi(-x).
\]

\medskip
\noindent\textbf{(ii) Within the critical window.}\quad
For $y\ge0$, set $k_n=\lfloor y\sqrt n\rfloor$ and $m_n=n-k_n\sim n$.
The shift at generation $m_n$ satisfies
\[
 \frac{t_n-m_n\theta_r}{\sqrt{m_n}}
 =\frac{t_n-n\theta_r+k_n\theta_r}{\sqrt{m_n}}
 \longrightarrow u+\theta_r y.
\]
Applying \cref{eq:critical-window-limit} to both terms in the ratio in
\cref{eq:conditional-split-tail} yields
\[
 \P_1(\tau>y\sqrt n\mid D_n)
 \longrightarrow \frac{\Phi(-(u+\theta_r y)/\sigma_r)}{\Phi(-u/\sigma_r)}.
\]

\medskip
\noindent\textbf{(iii) Above the critical window.}\quad
With the notation of \cref{eq:geometric-split-integral}, for $0\le k<n$ we have
\[
 \frac{\P_1(\tau-1=k,\,D_n)}{A_n}
 =\frac{\E[p_1]^k B_{n-k-1}(t_n)}{A_n}
 =\pi_n(k)G_n(k).
\]
Since $G_n(k)=0$ for $k\ge n$ and $\P_1(\tau>n,\,D_n)=\E[p_1]^n$,
the triangle inequality gives
\[
 \begin{aligned}
 &\sum_{k\ge0}\left|\P_1(\tau-1=k\mid D_n)-\pi_n(k)\right|\\
 &\quad\le
 \left|1-\frac{\P_1(D_n)}{A_n}\right|
 +\frac{\E[p_1]^n}{A_n}+\sum_{k\ge0}\pi_n(k)|G_n(k)-1|
 \longrightarrow0,
 \end{aligned}
\]
where the first two terms vanish by the proof of \cref{thm:moving-tilt}
and the last by \cref{eq:geometric-weighted-l1}.
Finally, suppose that $t_n/n\to\theta_r$. Then $q_n\to r$.
Put $a_n=\theta_r(r-q_n)$.
By \cref{eq:log-geometric-ratio} and continuity of $\theta_s$ at $r$,
$d_n\sim a_n\to0$. The total variation bound therefore gives, for $y\ge0$,
\[
 \P_1(a_n(\tau-1)>y\mid D_n)
 =\e^{-d_n(\lfloor y/a_n\rfloor+1)}+o(1)
 \longrightarrow \e^{-y}.
\]
This proves the exponential limit.\qed

{\bf Acknowledgement.}  The corresponding author is supported by National Natural Science Foundation of China (Grant No. 12671167).

\end{document}